\documentclass[11pt]{article}
\usepackage{lmodern,amsmath,amssymb,amsthm}
\usepackage[a4paper,margin=27mm]{geometry}

\newtheorem{theorem}{Theorem}
\newtheorem*{lemma}{Lemma}
\newcommand{\al}{\alpha_k(G)}
\newcommand{\neigh}{\sum_{u\in N(v)}}
\newcommand{\edges}{\sum_{uv\in E}}
\begin{document}

\title{A Caro--Wei bound for $k$-independence} 	

\author{
	Yair Caro\thanks{University of Haifa-Oranim, Kiryat Tiv’on, Israel}
	\and
	Raphael Yuster\thanks{Department of Mathematics, University of Haifa, Haifa 3498838, Israel}
} 

\date{}

\maketitle 

\begin{abstract}
Let $\alpha_k(G)$ denote the maximum cardinality of a vertex subset of a graph
$G$ inducing a subgraph of maximum degree at most $k$. We prove the Caro--Wei
type bound
\[
  \alpha_k(G)\geq \sum_{v\in V(G)}\frac{k+1}{\deg(v)+k+1},
\]
settling a conjecture of Bojilov, Caro, Hansberg and Nenov.
\end{abstract}

\section{Introduction}
Let $G=(V,E)$ be a finite simple graph on $n$ vertices. For an integer $k\ge 0$, let $\al$ be the largest
size of a set $S\subseteq V$ with $\Delta(G[S])\le k$. Write $r=k+1$ and $d_v=d_G(v)$.
Bojilov, Caro, Hansberg and Nenov~\cite{BCHN} conjectured that
\begin{equation}\label{eq:main}
  \al\ge \sum_{v\in V}\frac{r}{d_v+r}.
\end{equation}
Caro and Hansberg~\cite{CH} proved the lower bound $rn/(\lceil\bar d\rceil+r)$, where
$\bar d$ is the average degree. Kogan~\cite{K} proved $rn/(\bar d+r)$ and
listed~\eqref{eq:main} as Conjecture~2. We prove a refinement.

\begin{theorem}\label{t:1}
Set $p_v=r/(d_v+r)$ for each $v\in V$. Then
\[
  \al\ge \sum_{v\in V}p_v+\frac1r\edges(p_u-p_v)^2.
\]
\end{theorem}

\section{Proof}
We first give a way to assign several colors to each vertex so that every color
class induces a graph of maximum degree at most $k$.

\begin{lemma}
Let $m\ge1$ be an integer and let $a_v\in\{0,\ldots,m\}$ for each $v$.
If every $v$ with $a_v>0$ satisfies
\begin{equation}\label{eq:color}
   \neigh a_u < r(m-a_v+1),
\end{equation}
then $\al\ge m^{-1}\sum_v a_v$.
\end{lemma}
\begin{proof}
Give each $v$ a set $C_v$ of $a_v$ distinct colors from $\{1,\ldots,m\}$, minimizing
$\sum_{uv\in E}|C_u\cap C_v|$. Suppose a color in $C_v$ occurs on at least $r$
neighbors of $v$. Every color outside $C_v$ must also occur on at least $r$ neighbors,
since otherwise exchanging the two colors at $v$ decreases the sum. Counting these
$m-a_v+1$ colors gives $\sum_{u\in N(v)}a_u\ge r(m-a_v+1)$, contrary to~\eqref{eq:color}.
Thus every color class is $k$-independent. The largest has at least the average size.
\end{proof}

\begin{proof}[Proof of Theorem~\ref{t:1}]
Choose $x\in[0,1]^V$ maximizing
\[
 F(x)=\sum_v(2x_v-x_v^2)-\frac{2}{r}\edges x_u x_v.
\]
With all other coordinates fixed, the maximizing value of $x_v$ is
$\max\{0,1-\frac1r\sum_{u\in N(v)}x_u\}$. Thus
\begin{equation}\label{eq:stationary}
  x_v+\frac1r\neigh x_u=1\qquad\text{whenever }x_v>0.
\end{equation}
Multiplying by $x_v$ and summing over all vertices counts each edge twice, so
\[
  \sum_v x_v=\sum_v x_v^2+\frac2r\edges x_u x_v,\qquad
  \text{and hence}\qquad F(x)=\sum_v x_v.
\]
\noindent
For any integer $m\ge1$, set $a_v=\lfloor mx_v\rfloor$. If $a_v>0$, then
$\sum_{u\in N(v)}a_u\le mr(1-x_v)\le r(m-a_v)$.
The lemma gives $\al\ge\sum_v\lfloor mx_v\rfloor/m$.
Letting $m\to\infty$, we obtain $\al\ge\sum_v x_v=F(x)$.
Finally, using $2p_up_v=p_u^2+p_v^2-(p_u-p_v)^2$, we get
\[
 F(x)\ge F(p)
 =\sum_v\left(2p_v-\left(1+\frac{d_v}{r}\right)p_v^2\right)
      +\frac1r\edges(p_u-p_v)^2
 =\sum_v p_v+\frac1r\edges(p_u-p_v)^2.\qedhere
\]
\end{proof}

\section{Equality in the conjectured bound}
Equality in~\eqref{eq:main} implies equality in Theorem~\ref{t:1}.
Conversely, suppose equality holds in Theorem~\ref{t:1}. Since
$\al\ge\max_{x\in[0,1]^V}F(x)\ge F(p)=\al$, the vector $p$ maximizes $F$.
As $p_v>0$ for every $v$, it follows from~\eqref{eq:stationary} that
\[
  \neigh p_u=r(1-p_v)=d_vp_v.
\]
In each component, every neighbor of a vertex where $p_v$ is maximum
must have the same value. By connectivity, $p_v$ is constant on each
component. Thus each component is regular and the extra term in
Theorem~\ref{t:1} vanishes, giving equality in~\eqref{eq:main}.

Both sides of~\eqref{eq:main} are additive over components. For $k=0$
the equality graphs are disjoint unions of cliques. For $k=1$, Kogan's
Theorem~23~\cite{K} applied to each component shows that the components are
isolated vertices or complete graphs of even order with a perfect matching
removed. Conversely, each such nontrivial component has $\alpha_1=2$ and
gives equality. The component orders may differ.

\medskip
\noindent\textbf{For $k\ge2$, equality holds exactly for edgeless graphs.}
We prove that every graph of order $n>0$ and maximum degree at most $tr$,
where $t\ge1$ is an integer and $r\ge3$, has $\al>n/(t+1)$.

First let $t=1$. In a maximum cut $(A,B)$, each vertex has at most
$\lfloor r/2\rfloor$ neighbors on its own side. If the sides differ in size, we
are done. If some vertex has fewer than $r$ neighbors across the cut, move it
to the opposite side. The enlarged side has maximum degree at most $r-1$,
since $\lfloor r/2\rfloor+1\le r-1$. Otherwise the graph is $r$-regular and
bipartite. Delete one vertex of $A$ and add two of its neighbors to $A$.
Each new vertex has $r-1$ neighbors in the new set, and each remaining vertex
of $A$ has at most two.

For $t\ge2$, take a set $S$ of minimum size among those maximizing
$r|S|-e(G[S])$. Removing or adding one vertex shows that $\Delta(G[S])\le r-1$
and that every vertex outside $S$ has at least $r$ neighbors in $S$.
If $|S|\le n/(t+1)$, then $G-S$ has maximum degree at most $(t-1)r$ and
induction gives $\alpha_k(G-S)>(n-|S|)/t\ge n/(t+1)$.
This proves the claim. For a regular component of degree $d>0$ divisible by $r$, use the claim with
$t=d/r$. Otherwise, for $d>0$ and $r\nmid d$, the lemma with $m=\lceil d/r\rceil$
and all $a_v=1$ suffices, since $d<mr$ and $1/m>r/(d+r)$.

\section{Finding a set in polynomial time}
We show how to find in polynomial time a $k$-independent set of size at least
the right-hand side of~\eqref{eq:main}.
Work on one component of order $n$ at a time. If $r>n$, take all vertices.
On a $d$-regular component use the lemma with $m=d+r$ and all $a_v=r$.
Otherwise set $m=4n^3$ and consider $H(a)=m^2F(a/m)+\sum_v a_v$ on $[0,m]^V$.
Some edge has $|p_u-p_v|\ge r/(4n^2)$. Consequently
\[
 H(mp)=m(m+1)\sum_v p_v+\frac{m^2}{r}\edges(p_u-p_v)^2
 \ge m(m+1)\sum_v p_v+n^2.
\]
Starting at $mp$, round one coordinate at a time to whichever of its floor and ceiling
gives the larger value of $H$. Each step loses at most $1/4$, since in that coordinate
$H$ has the form $c-(a_v-b)^2$. Hence $H(a)\ge m(m+1)\sum_v p_v$.

Increase or decrease single coordinates by one within the box whenever this raises $H$.
Also allow decrements that leave $H$ unchanged. At termination, comparing $H$ with its values after
the two possible changes at $v$ gives, for $a_v>0$,
\[
 r(m-a_v)\le\sum_{u\in N(v)}a_u<r(m-a_v+1),
\]
where the left inequality is automatic for $a_v=m$. Multiply the left inequalities by
$a_v/r$ and sum to obtain $H(a)\le(m+1)\sum_v a_v$. The right inequalities
give~\eqref{eq:color}, so the lemma yields a set of size at least
$\sum_v a_v/m\ge\sum_v p_v$. There are polynomially many moves since
$rH$ is a polynomially bounded integer and ties decrease $\sum_v a_v$.
In the lemma, each improving exchange decreases an integer bounded by $m|E|$.

\section*{AI disclosure}
The proof was obtained by ChatGPT 6.3 Astra with minor involvement of the authors.
Both authors have independently verified all details and take full responsibility
for the contents of this paper.

\end{document}